\documentclass[a4paper,reqno,10pt]{amsart}

\usepackage{geometry}
\usepackage{graphicx}
\usepackage{times}
\usepackage{amsmath,amssymb}
\usepackage{booktabs}
\usepackage{longtable}
\usepackage{cite}
\usepackage[hidelinks]{hyperref}
\usepackage{hyperxmp}
\hypersetup{
  pdftitle={Weighted scoring committees with three alternatives},
  pdfauthor={Sascha Kurz},
  pdfsubject={A weighted scoring committee chooses one of three alternatives by applying the scoring rule with scores (1,s,0), 0 <= s <= 1, to the rankings of voters with nonnegative weights, and ties are broken lexicographically. For three voters we determine all realizable games for every s. The set of realizable games changes at exactly 48 critical values, which are algebraic of degree at most three, and at most 229 games are realizable for a single s. Of the 1068 games that occur at all, 122 are realizable for a single value of s only. One of them is realizable only at s=1/sqrt(2) and only with irrational weights, so a computation restricted to rational parameters misses it. For an arbitrary number n of voters we show that realizing weights can be chosen as polynomials in s of degree at most n-1 on each of finitely many intervals, which is sharp, and that the critical values are algebraic of degree at most n, a bound attained for every n >= 3. For four voters we determine the number of realizable games at seven parameters by an exact enumeration.},
  pdfkeywords={weighted committee games, scoring rules, social choice, algebraic critical values, hyperplane arrangements, Fourier-Motzkin elimination},
  pdfcopyright={Creative Commons Lizenz CC BY 4.0},
  pdflicenseurl={https://creativecommons.org}
}

\theoremstyle{plain}
\newtheorem{Theorem}{Theorem}[section]
\newtheorem{Proposition}[Theorem]{Proposition}

\newtheorem{Lemma}[Theorem]{Lemma}
\newenvironment{Proof}
{\pushQED{\qed}\begin{trivlist}\item[]{{\sc Proof.}}}{\popQED\end{trivlist}}
\newenvironment{ProofOf}[1]
{\pushQED{\qed}\begin{trivlist}\item[]{{\sc Proof of #1.}}}{\popQED\end{trivlist}}
\theoremstyle{definition}
\newtheorem{Definition}[Theorem]{Definition}
\newtheorem{Example}[Theorem]{Example}
\theoremstyle{remark}
\newtheorem{Remark}[Theorem]{Remark}

\newcommand{\N}{\mathbb{N}}
\newcommand{\Z}{\mathbb{Z}}
\newcommand{\Q}{\mathbb{Q}}
\newcommand{\R}{\mathbb{R}}

\makeatletter
\let\uppercasenonmath\@gobble
\def\@setauthors{%
  \begingroup
  \def\thanks{\protect\thanks@warning}%
  \trivlist
  \centering\normalsize \@topsep30\p@\relax
  \advance\@topsep by -\baselineskip
  \item\relax
  \author@andify\authors
  \def\\{\protect\linebreak}%
  \authors
  \endtrivlist
  \endgroup
}
\makeatother
\begin{document}

\title{Weighted scoring committees with three alternatives}
\author{Sascha Kurz}
\address{Lehrstuhl f\"ur Wirtschaftsmathematik, Universit\"at Bayreuth, 95440 Bayreuth, Germany}
\email{sascha.kurz@uni-bayreuth.de}
\date{}
\begin{abstract}
  A weighted scoring committee chooses one of three alternatives by applying the scoring rule with scores $(1,s,0)$,
  $0\le s\le 1$, to the rankings of voters with nonnegative weights, and ties are broken lexicographically. For three
  voters we determine all realizable games for every $s$. The set of realizable games changes at exactly $48$ critical
  values, which are algebraic of degree at most three, and at most $229$ games are realizable for a single $s$.
  Of the $1068$ games that occur at all, $122$ are realizable for a single value of $s$ only. One of them is
  realizable only at $s=1/\sqrt2$ and only with irrational weights, so a computation restricted to rational parameters
  misses it. For an arbitrary number $n$ of voters we show that realizing weights can be chosen as polynomials
  in $s$ of degree at most $n-1$ on each of finitely many intervals, which is sharp, and that the critical values are algebraic of degree at most $n$, a bound attained for every $n\ge3$.
  For four voters we determine the number of realizable games at seven parameters by an exact enumeration.



\end{abstract}

\maketitle

\section{Introduction}
\label{sec_intro}

A simple game with $n$ voters is a monotone Boolean function $v\colon\{0,1\}^n\to\{0,1\}$ with $v(0,\dots,0)=0$ and
$v(1,\dots,1)=1$, see \cite{taylor1999simple}. We interpret $1$ as ``yes'' and $0$ as ``no'', so that $v$ aggregates the
individual yes/no votes of the voters into a collective yes/no decision. A set of voters voting ``yes'' is called a
coalition. It is winning if $v$ takes the value $1$ on it and losing otherwise. The game is weighted if there are
nonnegative weights of the voters and a quota $q$ such that a coalition is winning if and only if its total weight is at
least $q$. Assume some realization of a weighted game by weights and a quota $q$. By rescaling we can assume that every
winning coalition has weight at least $q$ and every losing coalition has weight at most $q-1$. This is a system of
linear inequalities with integer coefficients, so that the vertices of the corresponding polyhedron are rational.
Multiplying a rational realization with the common denominator yields an integer realization. Hence every weighted
game can be realized with integer weights and an integer quota.

The situation changes for three instead of two alternatives. A weighted committee then applies a social
choice rule, here a scoring rule, to the rankings of voters who are counted with different weights, and the rule itself
depends on a real parameter $s$. Two weight vectors are equivalent if they induce the same map from preference profiles
to winners. The equivalence classes are called games below, and their number measures how sensitive a rule is to the weights
\cite{kurz2020weighted}. For three voters the classes for the plurality, Borda, and antiplurality rules were counted in
\cite{kurz2020weighted}, and \cite{mayer2021weighted} extended the computation to the scoring vectors $(1,s,0)$ with
$s\in\{0,0.1,\dots,1\}$ by integer linear programming. A finer grid with step $0.05$ was used in \cite{kurz2023art},
where it is remarked that exact numbers were not available for all $s$. Earlier lower bounds on the grid with step $0.05$ are contained
in \cite{mayer2018essays}. The numbers of \cite{mayer2021weighted} show an M-shaped dependence on $s$ with a dip at
$s=0.8$. This raises the questions how the number behaves between the grid points and whether it exceeds the largest
grid value somewhere.

Our main tool is a structure theorem for an arbitrary number $n$ of voters (Theorem~\ref{thm_degree}). There are finitely many
critical values, at which the set of realizable games changes, and each of them is an algebraic number of degree at most $n$.
Moreover, realizing weights can be chosen as polynomials in $s$ of degree at most $n-1$ on each of finitely many intervals.
This makes an exact classification possible. The bound on the weights is sharp
for every $n$ (Example~\ref{example_two} and Proposition~\ref{prop_sharp_weights}), and the bound on the critical values is attained for every
$n\ge3$ (Proposition~\ref{prop_sharp_degree}). The proof uses only Cramer's rule at a vertex of a polyhedron.

With this structure we answer both questions for three voters (Theorem~\ref{thm_count}). The number of realizable games is constant
between finitely many critical values, which we determine exactly. On the open intervals it decreases from $163$ to $147$
up to $s=\tfrac12$, jumps up to $217$ to the right of $\tfrac12$, and then increases to its maximum $229$, which is the
largest grid value. The dip at $s=0.8$ is an artifact of the grid: $\tfrac45$ is
a critical value, and both adjacent intervals attain the maximum. Some games are realizable for a single value of $s$
only. One of them requires $s=1/\sqrt2$ and irrational weights (Example~\ref{example_point}), so rational weights do
not suffice for irrational parameters, and no grid of rational parameters, however fine, detects all realizable games.
Both phenomena are caused by evaluating at rational grid points, so exact algebraic methods are needed for this problem.
The classification combines the structure theorem with an exact enumeration of the faces of a line arrangement.

Section~\ref{sec_model} introduces the model. Readers interested only in the results for three voters find them in
Section~\ref{sec_results} and Appendix~\ref{app_critical}. Section~\ref{sec_degree} contains the results for an arbitrary
number of voters, which Section~\ref{sec_proof} uses to prove the classification, and Section~\ref{sec_conclusion}
collects open questions and results for four voters, computed by the method of Appendix~\ref{app_four}. Appendix~\ref{sec_fme} describes
an independent check by Fourier--Motzkin elimination.

\section{Model}
\label{sec_model}

In this section we introduce scoring rules for an arbitrary number of alternatives, normalize them, and fix the notation
for three alternatives. Let $A=\{0,\dots,m-1\}$ be a set of $m\ge2$ alternatives, and let $P_m$ be the set of the $m!$
strict rankings of $A$, each written as the sequence of the alternatives from the best to the worst, for instance
$(0,1,2)$. A profile $\pi=(\pi_0,\dots,\pi_{n-1})\in P_m^n$ lists the rankings of $n\in\N_{>0}$ labeled
voters. A \emph{positional scoring rule} assigns a score $\lambda_j$ to the
alternative in position $j$ of a ranking, for $j=1,\dots,m$, as for plurality and the Borda count
\cite{zwicker2016introduction}.

Let $\operatorname{pos}_i(a)\in\{1,\dots,m\}$ be the position of $a\in A$ in the ranking $\pi_i$, and let
$w=(w_0,\dots,w_{n-1})\in\R^n_{\ge0}$ be the voter weights. For $\lambda=(\lambda_1,\dots,\lambda_m)\in\R^m$ the
weighted score of $a$ is
$$
  T_a(\pi;w,\lambda)=\sum_{i=0}^{n-1}w_i\,\lambda_{\operatorname{pos}_i(a)}.
$$
The winner is the smallest alternative with maximal weighted score, so ties are broken lexicographically. A
\emph{game} is any map $g\colon P_m^n\to A$. Different weights may induce the same game, and we are interested in the
games that arise from admissible scoring vectors and weights, which are specified below.

Applying an affine map $x\mapsto\alpha x+\beta$ with $\alpha>0$ to all scores multiplies every weighted score
by $\alpha$ and adds $\beta\sum_iw_i$, so winners and ties do not change. We assume $\lambda_1\ge\dots\ge\lambda_m$, i.e., a
higher position never earns fewer points. If $\lambda_1=\lambda_m$, all alternatives tie at every profile and $0$ always wins. Otherwise
$\tilde\lambda_j=(\lambda_j-\lambda_m)/(\lambda_1-\lambda_m)$ yields $\tilde\lambda_1=1$, $\tilde\lambda_m=0$, and
$1\ge\tilde\lambda_2\ge\dots\ge\tilde\lambda_{m-1}\ge0$.
For $m=3$ this leaves exactly the scoring vectors $\lambda=(1,s,0)$ with $s\in[0,1]$, which interpolate between plurality
($s=0$), Borda ($s=\tfrac12$), and antiplurality ($s=1$).

The two-alternative case connects the model to weighted games. For the vector $(1,0)$ and a coalition $C$ of the voters
that rank $0$ above $1$ we have $T_0=\sum_{i\in C}w_i$ and $T_1=\sum_{i\notin C}w_i$. Alternative $0$ wins if and only
if $\sum_{i\in C}w_i\ge\tfrac12\sum_iw_i$, which is a weighted game with quota half of the total weight. Only games with this quota arise, so general
weighted games with arbitrary quotas are not covered. Since $(1,0)$ is the only normalized scoring vector for two
alternatives, there is no parameter and, as in the Introduction, integer weights suffice. For three alternatives the
parameter $s$ enters the linear conditions on $w$, and this is why rational weights no longer suffice for irrational $s$
(Example~\ref{example_point}). The weights $w=0$ are excluded, since all scores would then be tied and the empty coalition
would be winning.

From now on $m=3$, $P=P_3$, and the scoring vector is $(1,s,0)$ with $s\in[0,1]$. We write $g_{w,s}$ for the game
induced by $w$ at $s$, and we say that $w$ \emph{realizes} $g$ at $s$ if $g=g_{w,s}$ and
$$
  w_0\ge w_1\ge\dots\ge w_{n-1}\ge0,\qquad w\neq0.
$$
As in \cite{kurz2020weighted,mayer2021weighted}, the ordering of the weights removes the duplicates
that arise from permuting voters of different weights, games are counted as maps without further identification, and the condition $w\neq0$
excludes the constant game induced by $w=0$.
For $w\neq0$ no game is constant: if every voter ranks $a$ last, then $a$ has score $0$, while the other two
alternatives have the total score $(1+s)\sum_iw_i>0$.

For a game $g\colon P^n\to A$ let $S_g\subseteq[0,1]$ be the set of all $s$ at which $g$ can be realized, and let
$N_n(s)$ be the number of games that can be realized at $s$. We write $N=N_3$. A value $s^\ast\in(0,1)$ is \emph{critical} if the set of
games that can be realized at $s$ is not constant on any neighborhood of $s^\ast$. Since positive multiples of $w$ realize
the same games, we may normalize the weights to the simplex
$$
  W_n=\Big\{w\in\R^n\,:\,w_0\ge\dots\ge w_{n-1}\ge0,\ \sum_iw_i=1\Big\}.
$$

\section{Three voters}
\label{sec_results}

In this section we state the classification for three voters and compare it with the literature. The proof is given
in Section~\ref{sec_proof}. The
values $N(0)=6$, $N(\tfrac12)=51$, and $N(1)=5$ are known from \cite{kurz2020weighted}.

\begin{Theorem}
  \label{thm_count}
  There are $48$ critical values in $(0,1)$, namely the $5$ rational numbers $\tfrac13$, $\tfrac12$, $\tfrac23$,
  $\tfrac34$, $\tfrac45$, $22$ quadratic and $21$ cubic irrationalities. Let $c_1<\dots<c_{48}$ be the critical values. They cut
  $(0,1)$ into $49$ open intervals. On each of them $N$ is constant, and it changes between adjacent intervals
  only at $c_4$, $c_8$, $c_{11}$, $c_{20}=\tfrac12$, $c_{32}=\tfrac23$, $c_{40}$, and $c_{44}$. From left to right it takes
  the values $163$, $155$, $151$, $147$, $217$, $221$, $225$, and $229$. At every critical value $N$ is smaller than on
  both adjacent intervals. Altogether $1068$ games can be
  realized for some $s\in[0,1]$. Of these, $946$ games have a set $S_g$ of positive length, and for $122$ games $S_g$
  consists of a single value of $s$. Every set $S_g$ is connected.
\end{Theorem}

\begin{figure}[htp]
  \centering
  \includegraphics[width=0.95\textwidth]{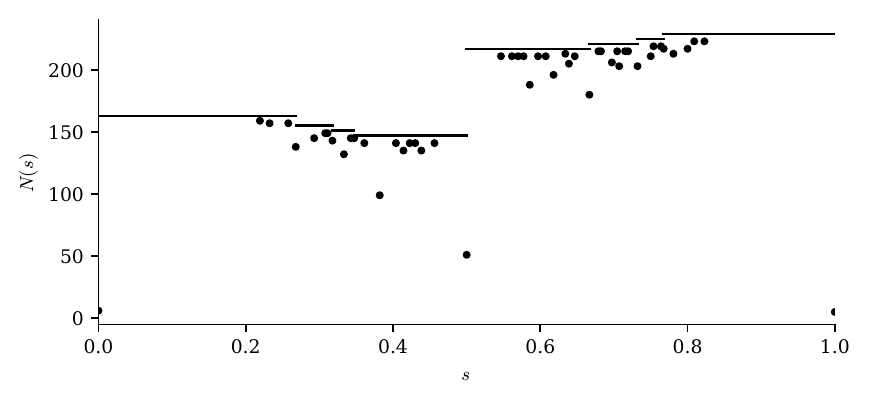}
  \caption{$N(s)$ on open intervals (lines) and at single points (dots).}
  \label{fig_count}
\end{figure}

Figure~\ref{fig_count} shows $N$. The critical values all lie in the interval $[0.21,0.83]$ and are listed in
Appendix~\ref{app_critical} together with the values of $N$. At every critical value the sets of games on the two adjacent intervals differ, but at $41$ of them $N$ takes the same
value on both sides. Among the seven values at which $N$ jumps, $c_4=2-\sqrt3$, $c_{40}=\sqrt3-1$, and $c_{44}=\tfrac{1+\sqrt{13}}{6}$ are
quadratic, and $c_8\approx0.318$ and $c_{11}\approx0.347$ are cubic. The
maximum $229$ is therefore attained for all $s\in(c_{44},1)$ except at the four critical values in this interval.
Table~\ref{tab_grid} gives $N$ on the grid $\{0,0.1,\dots,1\}$, in accordance with \cite{mayer2021weighted}. Among the
inner grid points only $\tfrac12$ and $0.8$ are critical values, so $N(0.8)=N(\tfrac45)=217$ is smaller than the
maximum on the adjacent intervals.

\begin{table}[htp]
  \centering
  \begin{tabular}{lccccccccccc}
    \toprule
    $s$ & $0$ & $0.1$ & $0.2$ & $0.3$ & $0.4$ & $0.5$ & $0.6$ & $0.7$ & $0.8$ & $0.9$ & $1$ \\
    \midrule
    $N(s)$ & $6$ & $163$ & $163$ & $155$ & $147$ & $51$ & $217$ & $221$ & $217$ & $229$ & $5$ \\
    \bottomrule
  \end{tabular}
  \caption{$N(s)$ on the grid with step $0.1$.}
  \label{tab_grid}
\end{table}

The games with a single-point set $S_g$, such as the game of Example~\ref{example_point} at $s=1/\sqrt2$, occur at $50$ values, namely $0$, $1$, and the critical values, and every one of
these values carries at least one such game. Appendix~\ref{app_critical} gives the numbers for the critical values, and
there are $4$ such games at $s=0$ and $5$ at $s=1$. The largest numbers occur at $s=\tfrac12$ ($21$ games) and at
$s=\tfrac{3-\sqrt5}{2}$ ($16$ games). Of the $122$ games, $45$ occur at rational and $77$ at irrational values of $s$.

\section{Polynomial weights and algebraic critical values}
\label{sec_degree}

In this section we show for every fixed number $n$ of voters that $[0,1]$ can be cut at finitely many algebraic
numbers of degree at most $n$ into points and open intervals such that on each of them every game is either realizable
everywhere or nowhere. In the first case a single weight vector whose entries are polynomials in $s$ of degree at most
$n-1$ with integer coefficients realizes the game on the whole cell. Example~\ref{example_two} below shows how polynomial
weights arise.

In the examples and constructions we write $x$, $y$, $z$ for the alternatives $0$, $1$, $2$ and describe a profile by the
rankings of the voters, for instance $(xyz,zyx)$ for $n=2$. A construction may number the voters differently from the
order of their weights, and the game is then taken after relabeling the voters in decreasing order of their weight.
Several arguments use that a tie can be forced by exchanging $x$ and $y$.

\begin{Lemma}
  \label{lemma_tie}
  Let $g$ be a game, and let $\pi$ be a profile and $\pi'$ the profile obtained from $\pi$ by exchanging $x$ and $y$ in
  all rankings. If $g$ selects $x$ at both $\pi$ and $\pi'$, then every weight vector $w$ that realizes $g$ at some $s$
  gives $x$ and $y$ the same score at $\pi$.
\end{Lemma}
\begin{Proof}
  The exchange interchanges the scores of $x$ and $y$, so $T_x(\pi')=T_y(\pi)$ and $T_y(\pi')=T_x(\pi)$. Since $x$
  wins at both profiles, we get $T_x(\pi)\ge T_y(\pi)=T_x(\pi')\ge T_y(\pi')=T_x(\pi)$.
\end{Proof}

\begin{Example}
  \label{example_two}
  Let $n=2$ and let $g$ be the game induced by the weights $(\tfrac34,\tfrac14)$ at $s=\tfrac34$. Consider the profile
  $\pi=(xyz,zyx)$ and the profile $\pi'=(yxz,zxy)$ obtained by exchanging $x$ and $y$ in both rankings. At $\pi$ the
  alternatives $x$ and $y$ have the scores $w_0$ and $s(w_0+w_1)$. At $s=\tfrac34$ both scores equal $\tfrac34$, and $z$ has
  the smaller score $\tfrac14$. By the tie-breaking rule $g$ selects $x$ at $\pi$ and at $\pi'$. By
  Lemma~\ref{lemma_tie} every $w$ that realizes $g$ at some $s$ satisfies $w_0=s(w_0+w_1)$, so $w$ is a positive multiple
  of $(s,1-s)$. The ordering $w_0\ge w_1$ of the weights then requires $s\ge\tfrac12$. A weight vector that does not depend on $s$ therefore realizes $g$
  at no more than one value of $s$, because the ratio $w_1/w_0=(1-s)/s$ is injective. We continue this example after
  Theorem~\ref{thm_degree}.
\end{Example}

All conditions on realizing weights are linear in $w$. For a profile and two alternatives $h\neq a$, the weighted
score of $h$ minus that of $a$ equals $r(s)w$, where the $i$th entry of the row vector $r(s)$ is the score of $h$
minus the score of $a$ in the ranking of voter $i$. This entry is one of $\pm1$, $\pm s$, and $\pm(1-s)$. The ordering
of the weights is expressed by the rows $e_0-e_1,\dots,e_{n-2}-e_{n-1},e_{n-1}$, where $e_i$ denotes the $i$th unit
vector. We collect all these rows in the set $R_n\subseteq\Z[s]^n$, which consists of the $6^n$ vectors with entries in
$\{\pm1,\pm s,\pm(1-s)\}$ and of the $n$ ordering vectors.

The polynomials in the following definition arise in the proof of Theorem~\ref{thm_degree} from Cramer's rule at a vertex
of a polyhedron. Their roots cut $[0,1]$ into cells on which the realizable games are constant.

\begin{Definition}
  \label{def_cells}
  Let $\mathcal{Q}_n$ be the set of all non-zero polynomials $r\,\operatorname{adj}(M)\,\beta$, where $r\in R_n$, $M$ is
  an $n\times n$ matrix with rows in $R_n$, and $\beta\in\{0,1\}^n$. Let $Z_n$ consist of $0$, $1$, and the roots in
  $(0,1)$ of the polynomials in $\mathcal{Q}_n$. The elements of $Z_n$ and the open intervals between two consecutive
  elements of $Z_n$ are the \emph{cells} of $[0,1]$.
\end{Definition}

The entries of $\operatorname{adj}M$ are signed $(n-1)\times(n-1)$ minors of $M$, hence integer polynomials of degree
at most $n-1$. The polynomials in the finite set $\mathcal{Q}_n$ thus have integer coefficients and degree at most $n$.

\begin{Theorem}
  \label{thm_degree}
  Let $n\in\N_{>0}$ and let $g$ be a game with $n$ voters.
  \begin{enumerate}
    \item[(a)] For every $s^\ast\in S_g$ there is $f\in\Z[s]^n$ with $\deg f_i\le n-1$ for all $i$ such that $f(s)$
          realizes $g$ at every $s\in[0,1]$ at which each polynomial in $\mathcal{Q}_n$ has the same sign as at $s^\ast$.
          In particular, $f$ realizes $g$ on the whole cell that contains $s^\ast$.
    \item[(b)] $S_g$ is a union of cells, and the set of games that can be realized at $s$ is constant on every open cell.
    \item[(c)] Every critical value lies in $Z_n$. There are finitely many critical values, and each of them
          is an algebraic number of degree at most $n$.
  \end{enumerate}
\end{Theorem}
\begin{Proof}
  Assume $S_g\neq\emptyset$. Since no game realized by $w\neq0$ is constant (Section~\ref{sec_model}), some profile has
  $g(\pi)\neq0$. As ties are broken in favor of the smallest alternative, $w$ realizes $g$ at $s$ if and only
  if $w_0\ge\dots\ge w_{n-1}\ge0$, $w\neq0$, and for every profile $\pi$ and every alternative $a\neq g(\pi)$ the score
  of $g(\pi)$ minus the score of $a$ is positive if $a<g(\pi)$ and nonnegative if $a>g(\pi)$. We write these
  conditions, except $w\neq0$, as $r(s)w\ge0$ and $r(s)w>0$ with $r\in R_n$ and call them the non-strict and the strict
  constraints of $g$. There is at least one strict constraint, the one for $a=0<g(\pi)$, and it implies $w\neq0$. All
  constraints are invariant under multiplication of $w$ with a positive scalar. So $g$ can be realized at $s$ if and only
  if the polyhedron
  $$
    \mathcal P_g(s)=\big\{w\in\R^n\,:\,r(s)w\ge0 \text{ for the non-strict and } r(s)w\ge1 \text{ for the strict constraints of } g\big\}
  $$
  is non-empty. The constraints of $\mathcal P_g(s)$ include the linearly independent rows $e_0-e_1,\dots,e_{n-2}-e_{n-1},e_{n-1}$,
  so $\mathcal P_g(s)$ contains no line. A non-empty polyhedron without lines has a vertex \cite{schrijver1986theory}.

  Let $s^\ast\in S_g$ and let $w^\ast$ be a vertex of $\mathcal P_g(s^\ast)$. Then there are $n$ constraints whose rows
  $r_0(s^\ast),\allowbreak\dots,\allowbreak r_{n-1}(s^\ast)$ are linearly independent and which hold with equality at
  $w^\ast$. Let $M$ be the matrix with the rows $r_0,\dots,r_{n-1}$, and let $\beta_j=1$ if the $j$th of these
  constraints is strict and $\beta_j=0$ otherwise. Then $M(s^\ast)w^\ast=\beta$, and Cramer's rule gives
  $w^\ast=\operatorname{adj}(M(s^\ast))\,\beta/\det M(s^\ast)$. Let
  $$
    f=\operatorname{sgn}\big(\det M(s^\ast)\big)\operatorname{adj}(M)\,\beta\in\Z[s]^n .
  $$
  Its entries have degree at most $n-1$, and $f(s^\ast)=|\det M(s^\ast)|\,w^\ast$ realizes $g$ at $s^\ast$. For every
  constraint of $g$ with row $r$, the polynomial $rf$ vanishes identically or equals $\pm q$ for some
  $q\in\mathcal{Q}_n$. If every polynomial in $\mathcal{Q}_n$ has the same sign at $s$ as at $s^\ast$, then $f(s)$
  satisfies all constraints of $g$ at $s$, because $f(s^\ast)$ satisfies them at $s^\ast$. This proves (a).

  By the intermediate value theorem every polynomial in $\mathcal{Q}_n$ has constant sign on every open cell, so (a)
  implies (b). If $t\in(0,1)\setminus Z_n$, then the open cell that contains $t$ is a neighborhood of $t$ on which
  the set of realizable games is constant by (b). So every critical value lies in $Z_n$, and every element of
  $Z_n\cap(0,1)$ is a root of a non-zero integer polynomial of degree at most $n$.
\end{Proof}

\begin{figure}[htp]
  \centering
  \includegraphics[width=0.62\textwidth]{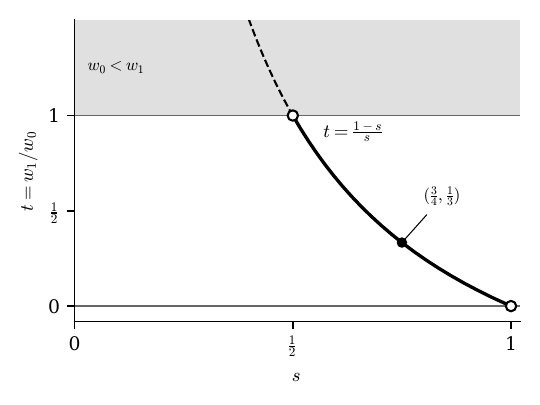}
  \caption{The ratio $t=w_1/w_0$ of the weights realizing $g$ in Example~\ref{example_two}.}
  \label{fig_example}
\end{figure}

\medskip\noindent\emph{Example~\ref{example_two}, continued.} We carry out the construction of the proof for $g$. The tie of
$x$ and $y$ at $\pi$ is a non-strict constraint with the row $r_0=(1-s,-s)$, the difference of the scores of $x$ and $y$.
At the profile $(yxz,yxz)$ the game $g$ selects $y$, which gives the strict constraint with the row $r_1=(1-s,1-s)$.
For the matrix $M$ with these two rows and $\beta=(0,1)$ we get $\det M=1-s>0$ and
$$
  f=\operatorname{adj}(M)\,\beta=\begin{pmatrix}1-s&s\\-(1-s)&1-s\end{pmatrix}\begin{pmatrix}0\\1\end{pmatrix}=(s,1-s).
$$
Each polynomial $rf$ for a constraint $r$ of $g$ vanishes identically or is a product of the factors $2s-1$ and
$s^2-3s+1$ and of factors without roots in $(0,1)$. Their only roots in $(0,1)$ are $\tfrac12$ and
$\tfrac{3-\sqrt5}{2}$, and they are positive at $s=\tfrac34$. All of them are therefore positive on $(\tfrac12,1)$, and
$f$ realizes $g$ on all of $(\tfrac12,1)$. This is the statement of
Theorem~\ref{thm_degree}(a) for the cell around $s=\tfrac34$, which here extends to a union of cells. At $s=\tfrac12$ the
weights $(\tfrac12,\tfrac12)$ are forced, and they tie $x$ and $y$ at $(yxz,xyz)$, where $g$ selects $y$. At $s=1$ the weights
$(1,0)$ are forced, and they tie $x$ and $y$ at $(xyz,yzx)$, where $g$ selects $y$. This shows $S_g=(\tfrac12,1)$, see Figure~\ref{fig_example}. The
polynomials $2s-1$ and $s^2-3s+1$ lie in $\mathcal Q_2$, so $\tfrac12$ and $\tfrac{3-\sqrt5}{2}$ belong to $Z_2$. Of
these two points only $\tfrac12$ is critical, see Remark~\ref{remark_sharp}.

\begin{Example}
  \label{example_point}
  Let $g$ be the game induced by the weights $(1+s,1,s)$ at $s^\ast=1/\sqrt{2}$. In each of the profiles
  $(xyz,yxz,yxz)$, $(xyz,yzx,zxy)$, and $(xyz,zyx,xyz)$, the alternatives $x$ and $y$ tie at $s^\ast$ and $z$ has a smaller
  score. The same holds after exchanging $x$ and $y$ in all rankings, so $g$ selects $x$ at all six profiles. By
  Lemma~\ref{lemma_tie} every weight vector $w$ that realizes $g$ at some $s$ is
  therefore annihilated by the three rows $(1-s,s-1,s-1)$, $(1-s,-1,s)$, and $(1-s,-s,1-s)$ of these ties. The first two ties hold for every $s$ under the weights $(1+s,1,s)$, and the third one holds if and only if
  $2s^2=1$. The determinant of the three rows equals $(1-s)(2s^2-1)$, so $w\neq0$ forces $s\in\{1/\sqrt2,1\}$. For $s=1$ the three rows force $w=(w_0,0,0)$, which does not
  realize $g$: if voter $0$ ranks $xyz$, voter $1$ ranks $yxz$, and voter $2$ ranks $yzx$, then $g$ selects $y$, while
  $(w_0,0,0)$ at $s=1$ selects $x$. Hence $S_g=\{1/\sqrt2\}$. At $s^\ast$ the three rows have rank $2$, so every realizing
  weight vector is a positive multiple of $(1+s^\ast,1,s^\ast)$, and $g$ has no rational weights.
\end{Example}

\begin{Remark}
  \label{remark_rational}
  Since $f$ in Theorem~\ref{thm_degree}(a) has integer coefficients, every game that can be realized at a rational
  value $s^\ast$ has rational weights at $s^\ast$, and hence integer weights. For irrational $s^\ast$ the weights $f(s^\ast)$ lie in
  $\Z[s^\ast]$, and Example~\ref{example_point} shows that rational weights need not exist.
\end{Remark}

The bound $n-1$ on the degree of the weights cannot be improved, not even locally on an open interval. The following
construction prescribes polynomial weights and then uses profiles with ties that force their ratios.

\begin{Proposition}
  \label{prop_sharp_weights}
  Let $n\ge 3$ be an integer and consider the $n$ polynomials
  \begin{align*}
    u_0&=(2-2s)^{n-3}, & u_j&=s(1-2s)(2-2s)^{n-3-j}\quad\text{for } 1\le j\le n-3,\\
    u_{n-2}&=s, & u_{n-1}&=(1-s^2)(2-2s)^{n-3}.
  \end{align*}
  Then there are a game $g$ with $n$ voters and an open interval $J\subseteq(0,\tfrac13)$ such that for every $s\in J$
  the weights realizing $g$ at $s$ are exactly the positive multiples of $U(s)=(u_0,\dots,u_{n-1})$, after ordering
  the voters by decreasing weight. The polynomials $u_0,\dots,u_{n-1}$ have integer coefficients and no common factor in
  $\Q[s]$, and $\deg u_{n-1}=n-1$. Every weight function $f\in\R[s]^n$ realizing $g$ on $J$ is of the form
  $\gamma(s)\,U(s)$ with $\gamma\in\R[s]\setminus\{0\}$ and has degree at least $n-1$.
\end{Proposition}
\begin{Proof}
  Let $s\in(0,\tfrac13)$. Then all $u_i$ are positive and $s(3-s^2)<1$. In this proof voter $i$ has the weight $u_i$. We use profiles at which
  $x$ and $y$ tie under the weights $U(s)$, identically in $s$, while $z$ has a smaller score. Exchanging $x$ and $y$ in all
  rankings gives a second profile with the same property, and a game induced by $U(s)$ selects $x$ at both profiles. By
  Lemma~\ref{lemma_tie} a weight vector $w$ that induces the same game ties $x$ and $y$ at these profiles, and each
  such profile yields a linear equation for $w$.

  We first treat $n=3$, where $U(s)=(1,s,1-s^2)$. In the profile $(xyz,xyz,yzx)$ the alternatives $x$ and $y$ both
  have the score $1+s$ under $U(s)$, and $z$ has the score $s(1-s^2)$. In the profile $(xzy,zyx,yzx)$ both $x$ and $y$
  have the score $1$, and $z$ has the score $s(3-s^2)<1$. The two ties give the equations
  $$
    (1-s)(w_0+w_1)=w_2\qquad\text{and}\qquad w_0=sw_1+w_2.
  $$
  Inserting the first into the second gives $sw_0=w_1$, and then $w_2=(1-s)(1+s)w_0$. The solutions are
  the multiples $w_0\,U(s)$.

  For general $n$ the voters $1,\dots,n-2$ play the role of voter $1$, and we use the following $n-1$ profiles.
  \begin{itemize}
    \item Voters $0,\dots,n-2$ rank $xyz$, and voter $n-1$ ranks $yzx$. The tie reads
          $(1-s)(w_0+w_1+\dots+w_{n-2})=w_{n-1}$.
    \item Voter $0$ ranks $xzy$, voters $1,\dots,n-2$ rank $zyx$, and voter $n-1$ ranks $yzx$. The tie reads
          $w_0=s(w_1+\dots+w_{n-2})+w_{n-1}$.
    \item For $1\le j\le n-3$: voter $0$ ranks $xzy$, voters $1,\dots,j-1$ rank $zyx$, voter $j$ ranks $xyz$, voters
          $j+1,\dots,n-2$ rank $yxz$, and voter $n-1$ ranks $yzx$. After subtracting the tie of the second profile,
          the tie reads $w_j=(1-2s)(w_{j+1}+\dots+w_{n-2})$.
  \end{itemize}
  The equations of the third kind give $w_j+\dots+w_{n-2}=(2-2s)(w_{j+1}+\dots+w_{n-2})$ for $1\le j\le n-3$, so they
  determine $w_{n-3},\dots,w_1$ successively from $w_{n-2}$, and
  $w_1+\dots+w_{n-2}=(2-2s)^{n-3}w_{n-2}$. The first two equations are those of the case $n=3$ with $w_1$ replaced by the
  sum $w_1+\dots+w_{n-2}$, so they give $sw_0=w_1+\dots+w_{n-2}$ and $w_{n-1}=(1-s^2)w_0$. Hence the solutions are
  the multiples of $U(s)$, and the $n-1$ equations are linearly independent. For $w=U(s)$ the
  common score of $x$ and $y$ is $(1+s)u_0$ in the first profile and at least $u_0$ in the others, while $z$ has the
  score $s(1-s^2)u_0$ in the first profile, $s(3-s^2)u_0<u_0$ in the second profile, and at most this in the third kind
  of profiles.

  Each difference of the weighted scores of two alternatives at a profile and each difference of two weights $u_i-u_j$
  is a polynomial in $s$, which either vanishes identically or has finitely many roots. There is an open interval
  $J\subseteq(0,\tfrac13)$ on which the game induced by $U(s)$ and the order of the voters by weight do not depend on
  $s$. Let $g$ be this game, with the voters ordered by decreasing weight. For $s\in J$ the weights $U(s)$ realize $g$,
  and every $w$ realizing $g$ at $s$ is a multiple of $U(s)$ by the above. Since $w\ge0$ and $w\neq0$, the multiple is
  positive. This proves the first claim.

  The polynomials $u_0=(2-2s)^{n-3}$ and $u_{n-2}=s$ are coprime. If $f\in\R[s]^n$ realizes $g$ on $J$, then $f(s)$
  is a multiple of $U(s)$ for every $s\in J$, so $f_iu_j-f_ju_i$ vanishes on $J$ and hence identically for all $i,j$.
  For $i=0$ and $j=n-2$ this gives $f_0\,s=f_{n-2}(2-2s)^{n-3}$, so $(2-2s)^{n-3}$ divides $f_0$. With
  $\gamma=f_0/(2-2s)^{n-3}\in\R[s]$ we obtain $f=\gamma U$, and $\gamma\neq0$ since $f(s)\neq0$. Hence $f$ has degree at least
  $\deg u_{n-1}=n-1$.
\end{Proof}

The next proposition shows that the bound $n$ on the degree of the critical values in Theorem~\ref{thm_degree} is
attained for every $n\ge3$. As in Example~\ref{example_point}, the critical value is an isolated point of the set $S_g$
of a suitable game $g$.

\begin{Proposition}
  \label{prop_sharp_degree}
  For an integer $n\ge3$ let
  $$
    \varphi_n(s)=s^{n-1}+(1-s)\sum_{i=1}^{n-2}(2-s)s^{n-1-i}(2-2s)^{i-1}-(2-s)(2-2s)^{n-2}.
  $$
  Then $\varphi_n\in\Z[s]$ is irreducible over $\Q$ of degree $n$. For $n\ge4$ it has a root $\theta_n$ with
  $2-\sqrt2<\theta_n<\tfrac23$, and every such root is a critical value. For $n=3$ the only real root $\theta_3$ of
  $\varphi_3$ is the critical value $c_{36}$ of Theorem~\ref{thm_count} and Appendix~\ref{app_critical}. In particular,
  for every $n\ge3$ there is a critical value of degree $n$.
\end{Proposition}

Table~\ref{tab_degn} lists $\theta_n$ and its minimal polynomial for $n\le6$. In these cases $\theta_n$ is the only root of
$\varphi_n$ in $(0,1)$.

\begin{table}[htp]
  \centering
  \begin{tabular}{rcl}
    \toprule
    $n$ & $\theta_n$ & minimal polynomial \\
    \midrule
    $3$ & $0.704402$ & $s^3-4s^2+8s-4$ \\
    $4$ & $0.643724$ & $s^4-10s^3+24s^2-24s+8$ \\
    $5$ & $0.618288$ & $3s^5-22s^4+68s^3-96s^2+64s-16$ \\
    $6$ & $0.605402$ & $5s^6-50s^5+180s^4-328s^3+320s^2-160s+32$ \\
    \bottomrule
  \end{tabular}
  \caption{Critical values of degree $n$ from Proposition~\ref{prop_sharp_degree}.}
  \label{tab_degn}
\end{table}

\begin{Proof}
  In this proof voter $i$ has the weight $f_i$ with
  $$
    f_0=s^{n-1}\qquad\text{and}\qquad f_i=(2-s)s^{n-1-i}(2-2s)^{i-1}\quad\text{for }1\le i\le n-1.
  $$
  These are positive for $s\in(0,1)$, and the $i$th coordinate of any weight vector refers to this voter. Let $\pi$ be the
  profile in which voter $0$ ranks $xzy$, voters $1,\dots,n-2$ rank $xyz$, and voter $n-1$ ranks $yzx$. For
  $0\le i\le n-2$ the profile $\pi^{(i)}$ arises from $\pi$ by letting voter $i$ rank $yxz$ and voter $i+1$ rank $xzy$ if
  $i+1\le n-2$ and $yxz$ if $i+1=n-1$. Under weights $w$ the score of $x$ minus that of $y$ at $\pi$ is
  $w_0+(1-s)(w_1+\dots+w_{n-2})-w_{n-1}$. Passing from $\pi$ to $\pi^{(0)}$ changes it by $(s-2)w_0+sw_1$, and passing
  to $\pi^{(i)}$ with $i\ge1$ changes it by $(2s-2)w_i+sw_{i+1}$. Since $sf_1=(2-s)f_0$ and $sf_{i+1}=(2-2s)f_i$, both
  changes vanish for $w=f(s)$, and the difference equals $\varphi_n(s)$ at all $n$ profiles.

  Substituting $s=2u$ gives $f_i(2u)=2^{n-1}(1-u)u^{n-1-i}(1-2u)^{i-1}$ for $i\ge1$, so
  $$
    R(u)=\frac{\varphi_n(2u)}{2^{n-1}}=u^{n-1}+(1-u)\sum_{i=1}^{n-2}u^{n-1-i}(1-2u)^{i}-(1-u)(1-2u)^{n-2}
  $$
  has integer coefficients. Modulo $2$ we get $R\equiv u^{n-1}+(1+u)(u+\dots+u^{n-2})+1+u\equiv1$, so all coefficients of $R$
  except the constant term are even and the constant term is odd. Only the sum contributes to $u^n$, with the coefficient
  $-\sum_{i=1}^{n-2}(-2)^i\equiv2\pmod 4$. Hence $u^nR(1/u)$ satisfies Eisenstein's criterion for the prime $2$, and
  $R$ and $\varphi_n$ are irreducible over $\Q$ of degree $n$.

  Summing the geometric series gives $(2-3s)\varphi_n(s)=-s^{n+1}-(2-s)(s^2-4s+2)(2-2s)^{n-2}$. For $0<s\le2-\sqrt2$ we
  have $2-3s>0$ and $s^2-4s+2\ge0$, so $\varphi_n(s)<0$. At $s=\tfrac23$ all $f_i$ with $i\ge1$ equal
  $\tfrac43(\tfrac23)^{n-2}$, and $\varphi_n(\tfrac23)=(4n-14)(\tfrac23)^{n-2}/9$. For $n\ge4$ this is positive, and
  $\varphi_n$ has a root $\theta_n\in(2-\sqrt2,\tfrac23)$. For $n=3$ we get $\varphi_3=s^3-4s^2+8s-4$, which is the minimal
  polynomial of the critical value $c_{36}\approx0.7044$ in Appendix~\ref{app_critical}. Its derivative $3s^2-8s+8$ is
  positive, so $c_{36}$ is its only real root, and from here on let $n\ge4$.

  At $\theta_n$ the alternatives $x$ and $y$ tie at all $n$ profiles under $f(\theta_n)$, and no voter ranks $z$ first.
  Let $\omega_2$ be the total weight of the voters who rank $z$ second, and $\omega_3$ that of the voters who rank $z$ last.
  Then $x$ and $y$ receive $\tfrac12(\omega_2+(1+\theta_n)\omega_3)$ each, and $z$ receives $\theta_n\omega_2$. So $z$ does
  not exceed $x$ and $y$ if $(2\theta_n-1)\omega_2\le(1+\theta_n)\omega_3$. Since $\theta_n<\tfrac23$ we have
  $(2\theta_n-1)/(1+\theta_n)<\tfrac15$, and it suffices to show $\omega_2\le5\omega_3$ at all $n$ profiles. For
  $s\in[2-\sqrt2,\tfrac23]$ we have $f_1/f_0=(2-s)/s\ge2$ and $1\le f_{i+1}/f_i=(2-2s)/s\le\sqrt2<\tfrac32$ for $i\ge1$. In
  particular $f_0\le\tfrac12f_1\le\tfrac12f_k$ and $f_k\le f_{n-2}$ for $1\le k\le n-2$, and $f_{n-1}\le\tfrac32f_{n-2}$.
  At $\pi^{(n-3)}$ voter $n-3$ ranks $z$ last and the voters $0$, $n-2$, $n-1$ rank $z$ second, so
  $$
    \omega_2=f_0+f_{n-2}+f_{n-1}\le\big(\tfrac12+\tfrac32+\tfrac94\big)f_{n-3}<5\omega_3.
  $$
  At every other profile voter $n-2$ ranks $z$ last, and among the voters $1,\dots,n-3$ at most one ranks $z$ second. Hence
  $\omega_2\le f_0+f_{n-2}+f_{n-1}\le3f_{n-2}\le3\omega_3$.

  Let $g$ be the game induced by $f(\theta_n)$ at $\theta_n$, where the voters are relabeled in decreasing order of their
  weight. At each of the $n$ profiles $x$ and $y$ have the
  maximal score, so $g$ selects $x$, also after exchanging $x$ and $y$ in all rankings. By Lemma~\ref{lemma_tie} every $w$
  that realizes $g$ at some $s\in[0,1]$ gives $x$ and $y$ the same score at all $n$ profiles. Subtracting the
  equation at $\pi$ from those at $\pi^{(0)},\dots,\pi^{(n-2)}$ yields
  $sw_1=(2-s)w_0$ and $sw_{i+1}=(2-2s)w_i$ for $1\le i\le n-2$. For $s=0$ these force $w_0=\dots=w_{n-2}=0$, and
  the equation at $\pi$ gives $w_{n-1}=0$. For $s>0$ they give $w=w_0f(s)/s^{n-1}$, where $w_0\neq0$ since $w\neq0$, and the equation
  at $\pi$ becomes $w_0\varphi_n(s)/s^{n-1}=0$. Hence $g$ is realizable only at the finitely many roots of $\varphi_n$. It is realizable at $\theta_n$ but at no
  other point of a neighborhood of $\theta_n$, so $\theta_n$ is critical.
\end{Proof}

\begin{Remark}
  \label{remark_sharp}
  The bound $n-1$ on the degree of the weights is attained for every $n\ge2$, by Example~\ref{example_two} for $n=2$
  and by Proposition~\ref{prop_sharp_weights} for $n\ge3$. The bound $n$ on the degree of the critical values is
  attained for every $n\ge3$ by Proposition~\ref{prop_sharp_degree}. For $n=1$ there is no critical
  value, and $2$ games are realizable. For $n=2$ the only critical value is $\tfrac12$, and $11$ games are realizable
  altogether. The number $N_2(s)$ equals $2$ at $s=0$ and $s=1$, $4$ on $(0,\tfrac12]$, and $6$ on $(\tfrac12,1)$. These numbers follow from the analogue of the computation in Section~\ref{sec_proof} for
  $n=2$, where $W_2$ is a segment that is cut into points and open segments by the zeros of the score differences.
  The sets of games on $(0,\tfrac12)$ and $(\tfrac12,1)$ differ, so $\tfrac12$ is critical, while the root
  $\tfrac{3-\sqrt5}{2}$ of $s^2-3s+1\in\mathcal Q_2$ is not, since the same four games are realizable at every
  $s\in(0,\tfrac12)$.
\end{Remark}

\begin{Remark}
  \label{remark_chirotope}
  By Theorem~\ref{thm_degree}(a) the set of games that can be realized at $s$ depends only on the signs of the
  polynomials in $\mathcal{Q}_n$ at $s$. Already the signs of the $n\times n$ determinants with rows in $R_n$ suffice.
  They form the chirotope of the vectors $r(s)$ with $r\in R_n$, which determines all sign vectors
  $(\operatorname{sgn} r(s)w)_{r\in R_n}$ with $w\in\R^n$ \cite[Sections~3.5 and~3.7]{bjorner1999oriented}. For $n=3$
  this is used in Lemma~\ref{lemma_type} below.
\end{Remark}

\begin{Remark}
  \label{remark_m}
  The proof of Theorem~\ref{thm_degree} uses only that all constraints are linear in $w$ with coefficients of degree at
  most $1$ in the parameter. For $m\ge3$ alternatives and the normalized scoring vector $(1,\lambda_2,\dots,\lambda_{m-1},0)$ with
  $1\ge\lambda_2\ge\dots\ge\lambda_{m-1}\ge0$ the coefficients are differences $\lambda_j-\lambda_k$ with $\lambda_1=1$ and $\lambda_m=0$. The same proof
  shows that every game realizable at a parameter vector $p$ is realized by weights $f_i\in\Z[\lambda_2,\dots,\lambda_{m-1}]$ of total
  degree at most $n-1$ at every parameter vector at which the finitely many polynomials $r\,\operatorname{adj}(M)\,\beta$,
  now of total degree at most $n$, have the same signs as at $p$. The set of realizable games can therefore change only on
  finitely many algebraic hypersurfaces of degree at most $n$.
\end{Remark}

\section{Proof of Theorem~\ref{thm_count}}
\label{sec_proof}

We apply Theorem~\ref{thm_degree} to $n=3$ and enumerate the faces of a line arrangement in $W_3$ at finitely many
values of $s$.

\begin{figure}[htp]
  \centering
  \includegraphics[width=0.55\textwidth]{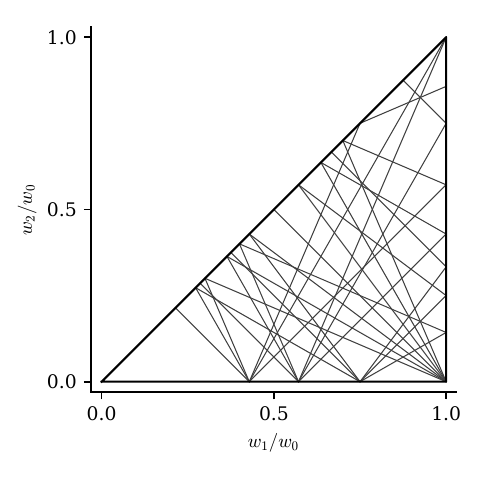}
  \caption{The score-equality lines in the weight triangle for $s=\tfrac37$.}
  \label{fig_triangle}
\end{figure}

For fixed $s$ every game realizable at $s$ is induced by a point of the triangle $W_3$. The sign of a score difference
at a profile is the sign of $r(s)w$ for some $r\in R_3$, and the zero sets of these linear forms cut $W_3$ into
relatively open faces, see \cite{zaslavsky1975facing} for arrangements in general. Figure~\ref{fig_triangle} shows the
arrangement for $s=\tfrac37$ in the coordinates $w_1/w_0$ and $w_2/w_0$. The signs of all $r(s)w$, and hence the game
induced by $w$, are constant on every face. The games realizable at $s$ are therefore exactly the games of the faces. Since the
three ordering vectors $e_0-e_1$, $e_1-e_2$, $e_2$ of $R_3$ define the sides of $W_3$, every face is bounded and has a
vertex in its closure. Several faces can give the same game, so we count games and not faces.

\begin{Lemma}
  \label{lemma_type}
  Let $I\subseteq(0,1)$ be an open interval that contains no root of any non-zero polynomial of the form
  $\det(r,r',r'')$ with $r,r',r''\in R_3$. Then the set of sign vectors $(\operatorname{sgn}r(s)w)_{r\in R_3}$ with
  $w\in W_3$ does not change for $s\in I$. Its elements correspond to the faces of the arrangement within $W_3$, so the
  set of games realizable at $s$ does not change either.
\end{Lemma}
\begin{Proof}
  Each polynomial $\det(r,r',r'')$ with $r,r',r''\in R_3$ vanishes identically or has no root in $I$. Hence the
  chirotope $(r,r',r'')\mapsto\operatorname{sgn}\det(r(s),r'(s),r''(s))$ of the vectors $r(s)$ does not depend on $s\in I$. Since $R_3$ contains the basis
  $e_0-e_1$, $e_1-e_2$, $e_2$ of $\R^3$, the chirotope determines all sign vectors $(\operatorname{sgn}r(s)w)_{r\in R_3}$
  with $w\in\R^3$. The non-zero vectors $(\operatorname{sgn}\det(r(s),r'(s),r''(s)))_{r''\in R_3}$ and their negatives
  are the sign vectors of the lines $r(s)^\perp\cap r'(s)^\perp$ without $0$, and every non-zero sign vector arises
  from finitely many of them by taking in each coordinate the first non-zero entry
  \cite[Sections~3.5 and~3.7]{bjorner1999oriented}. Finally, $w\neq0$ has a positive multiple in $W_3$ if and only if
  its sign vector is nonnegative at the three ordering vectors, and the game induced by $w$ at $s$ is obtained from
  its sign vector by a rule that does not depend on $s$.
\end{Proof}

For the computation we keep one vector of each pair $\pm r$. Up to sign, $R_3$ consists of $108$ score-difference
vectors and the $3$ ordering vectors, so we work with $111$ representatives and index sign vectors by them. After
dividing by the content and fixing the sign of the leading coefficient, the non-constant determinants $\det(r,r',r'')$
with $r,r',r''\in R_3$ give $920$ distinct polynomials of degree at most three, and every determinant is an integer or an
integer multiple of one of them. Their roots in $(0,1)$ are $207$ \emph{candidate values}: $9$ rational numbers,
$42$ quadratic and $156$ cubic irrationalities. By Lemma~\ref{lemma_type} the set of realizable games is constant on
each open interval between consecutive elements of $\{0,1\}$ and the candidate values, and every critical value is a
candidate value. Together these are $209$ points and $208$ open intervals. Each of them is a union of cells of
Definition~\ref{def_cells}, since $r\operatorname{adj}(M)\,e_i=\det M$ for the $i$th row $r$ of $M$, so that every non-zero
determinant with rows in $R_3$ lies in $\mathcal Q_3$ (take $\beta=e_i$) and $Z_3$ contains the candidate values.

\begin{ProofOf}{Theorem~\ref{thm_count}}
  The computation is carried out in exact arithmetic and consists of the following steps.
  \begin{enumerate}
    \item Number the six rankings $\rho_0,\dots,\rho_5$ lexicographically, from $(0,1,2)$ to $(2,1,0)$. The profile
      $(\rho_{j_0},\rho_{j_1},\rho_{j_2})$ of the voters $0,1,2$ gets the number $36j_0+6j_1+j_2$. For a profile $\pi$ and
      two alternatives $h,k$ the row $r_{\pi,h,k}$ has the entries $\lambda_{\operatorname{pos}_i(h)}-\lambda_{\operatorname{pos}_i(k)}$
      for the voters $i=0,1,2$ and the scoring vector $\lambda=(1,s,0)$. It describes the score difference $T_h-T_k$, and
      its entries are $\pm1$, $\pm s$, or $\pm(1-s)$. We replace every row and its negative by the one whose first
      non-zero entry is positive on $(0,1)$.
    \item Compute all determinants $\det(r,r',r'')$ with $r,r',r''\in R_3$ as polynomials in $\Z[s]$. Discard the zero
      polynomial and constants, divide each polynomial by its content, and give it a positive leading coefficient. This
      leaves the $920$ polynomials. A polynomial of degree two or three is reducible over $\Q$ if and only if it has a
      rational root, which gives the factorization. Isolate the roots of the irreducible factors in $(0,1)$ by Sturm
      sequences, refine the isolating intervals until those of different roots are disjoint, and sort the roots. This
      gives the $209$ points and the $208$ open intervals, and we choose a rational point in each interval.
    \item For each of the $417$ points and intervals, using the chosen point for an interval, determine the sign of each
      of the $920$ polynomials at $s$, which gives the sign of every determinant $\det(r,r',r'')$. For rational $s$ this
      is an evaluation. An irrational candidate value $\alpha$ is represented by its minimal polynomial $p\in\Z[s]$ and a
      rational interval that contains $\alpha$ and no other root of $p$. For $q\in\Z[s]$ we have $q(\alpha)=0$ if and only
      if $p$ divides $q$. Otherwise the interval is bisected until rational interval arithmetic excludes zero for $q$.
    \item For every pair $r,r'$ of the $111$ representatives, the ordering vectors included, with $r(s)$ and $r'(s)$
      linearly independent, that is $\det(r,r',r'')\neq0$ for some $r''\in R_3$, consider the sign vector
      $X=(\operatorname{sgn}\det(r,r',r''))_{r''\in R_3}$ of their cross product. If its entries at the three ordering
      vectors are all $\ge0$ we keep $X$, if they are all $\le0$ we keep $-X$, and otherwise we discard the pair. The kept
      vectors are the sign vectors of the vertices of the arrangement in $W_3$.
    \item The sign vectors of all faces in $W_3$ are the vectors obtained from the vertex sign vectors by repeated
      composition, where $(X\circ Y)_{r}=X_{r}$ if $X_{r}\neq0$ and $(X\circ Y)_r=Y_r$ otherwise. Starting from the vertex
      vectors, we add $X\circ Y$ for pairs $X,Y$ in the set until it no longer grows. Since $\circ$ is associative, it
      suffices to take $Y$ among the vertex vectors. The dimension of the face with sign vector $X$ is $2$ minus the rank
      of the vectors $r(s)$ with $X_r=0$. For $s\in(0,1)$ this rank is $2$ if $\det(r,r',r'')\neq0$ for some $r,r'$ with
      $X_r=X_{r'}=0$ and some $r''\in R_3$, and otherwise it is $1$ if $X_r=0$ for some $r$ and $0$ if there is no such
      $r$. At $s=0$ and $s=1$ the rank is computed directly.
    \item A face with sign vector $X$ gives the winner $h$ at the profile $\pi$ if $X_{r_{\pi,h,k}}\ge0$ for all $k>h$
      and $X_{r_{\pi,h,k}}>0$ for all $k<h$, where $X_{-r}=-X_r$. The $216$ winners in the order of the profile numbers
      form the game of the face. The set of realizable games at $s$ is the set of games of all faces.
    \item A candidate value is critical if the sets of games at the value and on the two adjacent intervals are not all
      equal. The counts of Theorem~\ref{thm_count} follow from the sets of games at the $417$ points and intervals. A game
      is counted once, and $S_g$ is the union of the points and intervals in which it occurs. It is connected if they are
      consecutive, and it is a single point if $g$ occurs at exactly one point and on no interval. Four games occur on
      exactly one open interval and nowhere else, so that counting the games that occur at exactly one of the $417$ points
      and intervals would give $126$ instead of $122$.
  \end{enumerate}
  To see that the steps 4 and 5 give the faces, note that a vertex of the arrangement in $W_3$ is a ray of the cone
  $C=\{w:w_0\ge w_1\ge w_2\ge0\}$ that lies in two linearly independent planes $r(s)^\perp$ and $r'(s)^\perp$. Its
  direction is $\pm r(s)\times r'(s)$, and $r''(s)\cdot(r(s)\times r'(s))=\det(r(s),r'(s),r''(s))$ gives the sign vector
  of step 4. A face consists of the positive combinations of the vertices in its closure. If the coefficients decrease
  fast enough, the sign of $r(s)w$ is the sign of the first non-zero value of $r(s)$ at these vertices, which is the
  composition of step 5. Conversely every composition is the sign vector of a point of $C\setminus\{0\}$ and hence of a
  face. By Lemma~\ref{lemma_type} the steps~4 to~6 give the same result at every point of an open interval, so one rational point per interval suffices.
\end{ProofOf}

The following values allow one to check an implementation. The $108$ score-difference vectors define $100$ distinct
lines, and together with the three sides of $W_3$ these are $103$ lines. Of these, $46$ meet $W_3$, among them the three
sides, and $32$ meet its interior, at every $s\in(0,1)$ outside the candidate values. Table~\ref{tab_check} lists the
numbers of faces, which are the same on all $208$ open intervals, although $N$ varies between $147$ and $229$ there.
Since $s\mapsto1-s$ maps the set of entries $\{\pm1,\pm s,\pm(1-s)\}$ to itself, the arrangement at $1-s$ coincides with
that at $s$. So the candidate values are symmetric about $\tfrac12$, while the games and hence the critical values are not.
Further check values are $N(\tfrac15)=163$ and $N(\tfrac35)=217$. The $920$ polynomials have degree one, two, and three in $21$,
$176$, and $723$ cases. The nine rational candidate values are the fractions in $(0,1)$ with denominator at most $5$. The
irrational ones are the roots in $(0,1)$ of $41$ irreducible quadratic and $148$ irreducible cubic polynomials, where one
quadratic and eight cubic polynomials have two roots in $(0,1)$. With the signs of the $920$ polynomials the games of
all faces at all $417$ points and intervals are obtained in about one minute on a single processor core.

\begin{table}[htp]
  \centering
  \setlength{\tabcolsep}{8pt}
  \begin{tabular}{lcccc}
    \toprule
    $s$ & vertices & edges & two-dimensional faces & faces \\
    \midrule
    open interval, e.g.\ $3/7$ & $173$ & $353$ & $181$ & $707$ \\
    $1/5$ and $4/5$ & $163$ & $338$ & $176$ & $677$ \\
    $1/4$ and $3/4$ & $159$ & $332$ & $174$ & $665$ \\
    $1/3$ and $2/3$ & $115$ & $262$ & $148$ & $525$ \\
    $2/5$ and $3/5$ & $165$ & $341$ & $177$ & $683$ \\
    $1/2$ & $16$ & $31$ & $16$ & $63$ \\
    $0$ and $1$ & $4$ & $5$ & $2$ & $11$ \\
    \bottomrule
  \end{tabular}
  \caption{Numbers of faces of the arrangement in $W_3$.}
  \label{tab_check}
\end{table}

\section{Discussion and open questions}
\label{sec_conclusion}

In this section we collect open questions and indicate how far the methods extend. For three voters every set $S_g$ is
connected, possibly a single point. We do not know whether this holds for all $n$. A related question is whether a single
polynomial weight vector realizes $g$ on a neighborhood of every interior point of $S_g$. Theorem~\ref{thm_degree} only
gives one weight vector per cell. A third question is a description of the games that can be realized only for a single
value of $s$. Example~\ref{example_point} suggests characterizing them by the ties forced by the game and the
determinant that these ties make vanish.

For $n\ge4$ it is open how many critical values of degree $n$ occur and how they are distributed in $(0,1)$.

For $n=4$ we computed $N_4$ at the seven parameters in Table~\ref{tab_n4} by an exact enumeration of the faces of the
arrangement in the closed simplex $W_4$, which is described in Appendix~\ref{app_four}. The parameters are the fractions $p/2003$ of Table~\ref{tab_n4}.
None of them is a root of a polynomial in $\mathcal{Q}_4$. Indeed, the absolute values of the coefficients of an entry of a row in $R_4$ sum to at most $2$.
This sum is at most $6\cdot2^3=48$ for a $3\times3$ minor, at most $4\cdot48$ for an entry of
$\operatorname{adj}(M)\,\beta$, and at most $4\cdot2\cdot4\cdot48=1536$ for a polynomial in $\mathcal{Q}_4$. By the
rational root theorem $p/2003$ with $0<p<2003$ is a root of an integer polynomial only if $2003$ divides its leading
coefficient, which is non-zero and smaller than $2003$ in absolute value here. So each parameter lies in an open cell.

\begin{table}[htp]
  \centering
  \begin{tabular}{lccccccc}
    \toprule
    $s$ & $\tfrac{200}{2003}$ & $\tfrac{601}{2003}$ & $\tfrac{801}{2003}$ & $\tfrac{1102}{2003}$ & $\tfrac{1402}{2003}$
        & $\tfrac{1603}{2003}$ & $\tfrac{1803}{2003}$ \\
    $\approx$ & $0.1$ & $0.3$ & $0.4$ & $0.55$ & $0.7$ & $0.8$ & $0.9$ \\
    \midrule
    $N_4(s)$ & $160769$ & $148654$ & $145797$ & $181606$ & $189511$ & $201373$ & $207754$ \\
    \bottomrule
  \end{tabular}
  \caption{$N_4(s)$ at seven parameters in open cells.}
  \label{tab_n4}
\end{table}

The values show the same pattern as for $n=3$, a decrease up to $s=\tfrac12$ and a jump afterwards. At the grid point
$s=0.8$ the enumeration gives $N_4(\tfrac45)=167402$, which is much smaller than the value at $\tfrac{1603}{2003}$, so
the dip at $0.8$ also occurs for $n=4$. Since the critical values are algebraic numbers of degree up to four, a rational grid cannot
reveal the behavior between its points for $n=4$ either. A
complete classification for $n=4$ needs the roots of all $4\times4$ determinants with rows in $R_4$ and an exact
enumeration at each root and in each interval between them. Up to sign, $R_4$ consists of $648$ score-difference
vectors and $4$ ordering vectors. After dividing by the content and giving each polynomial a positive leading
coefficient, as for $n=3$, their determinants give $341432$ distinct non-constant polynomials of degree at most four.
Their roots in $(0,1)$ are $142021$ distinct algebraic numbers, among them $61$ rational and $119866$ quartic ones. So about $3\cdot10^5$ parameter
values are needed. This computation splits into independent tasks, one per parameter value, and would take of the order
of $10^4$ to $10^5$ core hours with the method of Appendix~\ref{app_four}, including the arithmetic in number fields at
the irrational roots. It is suited for a computing cluster and would determine all critical values for $n=4$.

For more than three alternatives the normalized scoring vector has several free coordinates, and the cells become
semialgebraic regions bounded by the hypersurfaces of Remark~\ref{remark_m}. Further directions are minimal integer
weights at rational $s$, power indices as functions of $s$ \cite{kurz2021influence}, and the choice of $s$ as a design
parameter \cite{hoerner2025successful}.

\appendix

\section{Fourier--Motzkin elimination}
\label{sec_fme}

This appendix describes a second computation of $N(s)$ at fixed rational values of $s$ by Fourier--Motzkin elimination.
It is not part of the proof of Theorem~\ref{thm_count} and serves as an independent check. Fourier--Motzkin elimination \cite{fourier1890solution,motzkin1983contributions}
decides the solvability of a linear system by eliminating one variable after the other, see
\cite[Section~12.2]{schrijver1986theory}. Realizing a game requires strict as well as non-strict inequalities because
of the lexicographic tie-breaking. Mixed systems are treated in \cite{francon1996recognizing}, and we include a short
proof.

\begin{Lemma}[{cf.~\cite[Section~3.2]{francon1996recognizing}}]
  \label{lemma_fme}
  Let a system of constraints $a_k\cdot x\le b_k$ for $k\in K_{\le}$ and $a_k\cdot x<b_k$ for $k\in K_{<}$ in the
  variables $x_1,\dots,x_d$ be given. Combine every constraint $k$ with $a_{k,1}>0$ with every constraint $l$ with
  $a_{l,1}<0$ by the positive combination that cancels $x_1$, and call the result strict if at least one of $k,l$ is
  strict. Keep all constraints with $a_{k,1}=0$. The resulting system in $x_2,\dots,x_d$ is solvable if and only if the
  original system is.
\end{Lemma}
\begin{Proof}
  Every solution of the original system solves the combined constraints, because a positive combination of
  inequalities is valid, and it is strict if it contains a strict inequality with a positive coefficient. Conversely let
  $(x_2,\dots,x_d)$ solve the new system. The constraints with $a_{k,1}>0$ bound $x_1$ from above and those with
  $a_{l,1}<0$ bound it from below. The combination of $k$ and $l$ states that the lower bound given by $l$ does not
  exceed the upper bound given by $k$, strictly if one of the two bounds is strict. Hence the largest lower bound is
  smaller than the smallest upper bound, or the two coincide and every constraint attaining one of them is non-strict,
  since otherwise its combination with a constraint attaining the other one would be a violated strict inequality. In
  both cases some value of $x_1$ satisfies all constraints. If no constraint bounds $x_1$ from above or none bounds it
  from below, then $x_1$ can be chosen sufficiently large or sufficiently small, respectively.
\end{Proof}

Let $n=3$ and let $s$ be rational. Every condition for realizing a game is homogeneous in $w$, and $w_0\ge w_1\ge
w_2\ge0$ with $w\neq0$ forces $w_0>0$, so we normalize $w_0=1$. A game $g$ is then realizable at $s$ if and only if the
system in $(w_1,w_2)$ that consists of $1\ge w_1\ge w_2\ge0$ and of the conditions $T_{g(\pi)}(\pi)-T_a(\pi)>0$ for
$a<g(\pi)$ and $T_{g(\pi)}(\pi)-T_a(\pi)\ge0$ for $a>g(\pi)$, for every profile $\pi$ and every alternative $a\neq g(\pi)$,
is solvable. Lemma~\ref{lemma_fme} decides this by eliminating $w_2$ and then $w_1$. The final system has no variables
and is solvable if and only if all its constant inequalities hold.

The games are found by a depth-first search over the winners of the $216$ profiles. The profiles are processed in a
fixed order, first the $6$ profiles with one ranking, then the $90$ profiles with two different rankings, and then the
$120$ profiles with three different rankings, each group in lexicographic order. At every node the three possible winners of
the next profile are tried, and the corresponding inequalities are added to the system of the parent node. Each
inequality is scaled so that its largest coefficient has absolute value $1$, and for each direction only the strongest
inequality is kept, where at equal bounds the strict one is preferred. A branch is cut as soon as the system is unsolvable, and every node at depth $216$ is a realizable
game. All computations use exact rational arithmetic.

The search returns $N(0)=6$, $N(\tfrac1{10})=163$, $N(\tfrac37)=147$, $N(\tfrac12)=51$, and $N(1)=5$. At the critical value
$\tfrac13$ it gives $N(\tfrac13)=132$, and $N(\tfrac{33}{100})=N(\tfrac{17}{50})=151$ on both sides, in accordance with
Theorem~\ref{thm_count}. The number of feasible nodes, the root included, is
between $798$ and $15038$ per value of $s$, and one value takes at most
half a minute in a simple single-threaded implementation. The sets of games, and not only their numbers, coincide
with those obtained by evaluating the game at one point in every face of the line arrangement of Section~\ref{sec_proof}.

\section{The critical values for three voters}
\label{app_critical}

The table lists the critical values $c_i$ in increasing order, together with $N(c_i)$, the values of $N$ on the
open intervals to the left and to the right of $c_i$, and the number of games $g$ with $S_g=\{c_i\}$. The seven indices at which $N$ differs between the two sides are printed in bold. An irrational $c_i$ is the unique root of the given
irreducible polynomial in the interval $(\delta-10^{-6},\delta+10^{-6})$, where $\delta$ is the displayed decimal.

{\small\renewcommand{\arraystretch}{0.95}
\begin{longtable}{rcccccc}
\toprule
$i$ & $c_i$ & minimal polynomial & $N$ left & $N(c_i)$ & $N$ right & games\\
\midrule\endhead
1 & $0.219224$ & $2s^{2}-5s+1$ & 163 & 159 & 163 & 1 \\
2 & $0.232408$ & $3s^{2}-5s+1$ & 163 & 157 & 163 & 1 \\
3 & $0.257773$ & $3s^{3}-9s^{2}+6s-1$ & 163 & 157 & 163 & 1 \\
\textbf{4} & $0.267949$ & $s^{2}-4s+1$ & 163 & 138 & 155 & 2 \\
5 & $0.292893$ & $2s^{2}-4s+1$ & 155 & 145 & 155 & 2 \\
6 & $0.307979$ & $s^{3}-6s^{2}+5s-1$ & 155 & 149 & 155 & 1 \\
7 & $0.311108$ & $s^{3}-s^{2}-3s+1$ & 155 & 149 & 155 & 1 \\
\textbf{8} & $0.317672$ & $s^{3}-3s^{2}+4s-1$ & 155 & 143 & 151 & 2 \\
9 & $\tfrac{1}{3}$ & --- & 151 & 132 & 151 & 3 \\
10 & $0.342702$ & $2s^{3}-7s^{2}+8s-2$ & 151 & 145 & 151 & 1 \\
\textbf{11} & $0.347296$ & $s^{3}-3s+1$ & 151 & 145 & 147 & 1 \\
12 & $0.361103$ & $s^{3}-s^{2}+3s-1$ & 147 & 141 & 147 & 1 \\
13 & $0.381966$ & $s^{2}-3s+1$ & 147 & 99 & 147 & 16 \\
14 & $0.403928$ & $s^{3}-3s^{2}+6s-2$ & 147 & 141 & 147 & 1 \\
15 & $0.414214$ & $s^{2}+2s-1$ & 147 & 135 & 147 & 2 \\
16 & $0.422650$ & $3s^{2}-6s+2$ & 147 & 141 & 147 & 1 \\
17 & $0.430160$ & $s^{3}-2s^{2}+3s-1$ & 147 & 141 & 147 & 1 \\
18 & $0.438447$ & $s^{2}-5s+2$ & 147 & 135 & 147 & 2 \\
19 & $0.456311$ & $s^{3}-4s^{2}+6s-2$ & 147 & 141 & 147 & 1 \\
\textbf{20} & $\tfrac{1}{2}$ & --- & 147 & 51 & 217 & 21 \\
21 & $0.546602$ & $s^{3}-3s^{2}+5s-2$ & 217 & 211 & 217 & 1 \\
22 & $0.561553$ & $s^{2}+3s-2$ & 217 & 211 & 217 & 1 \\
23 & $0.569840$ & $s^{3}-s^{2}+2s-1$ & 217 & 211 & 217 & 1 \\
24 & $0.577350$ & $3s^{2}-1$ & 217 & 211 & 217 & 1 \\
25 & $0.585786$ & $s^{2}-4s+2$ & 217 & 188 & 217 & 3 \\
26 & $0.596968$ & $2s^{3}-4s^{2}+1$ & 217 & 211 & 217 & 1 \\
27 & $0.607353$ & $s^{3}-4s^{2}+7s-3$ & 217 & 211 & 217 & 1 \\
28 & $0.618034$ & $s^{2}+s-1$ & 217 & 196 & 217 & 3 \\
29 & $0.633975$ & $2s^{2}-6s+3$ & 217 & 213 & 217 & 1 \\
30 & $0.638897$ & $s^{3}-2s^{2}+4s-2$ & 217 & 205 & 217 & 2 \\
31 & $0.646790$ & $s^{3}-5s^{2}+9s-4$ & 217 & 211 & 217 & 1 \\
\textbf{32} & $\tfrac{2}{3}$ & --- & 217 & 180 & 221 & 7 \\
33 & $0.678963$ & $2s^{3}-5s^{2}+s+1$ & 221 & 215 & 221 & 1 \\
34 & $0.682328$ & $s^{3}+s-1$ & 221 & 215 & 221 & 1 \\
35 & $0.697224$ & $s^{2}-5s+3$ & 221 & 206 & 221 & 2 \\
36 & $0.704402$ & $s^{3}-4s^{2}+8s-4$ & 221 & 215 & 221 & 1 \\
37 & $0.707107$ & $2s^{2}-1$ & 221 & 203 & 221 & 3 \\
38 & $0.715225$ & $s^{3}-s^{2}+3s-2$ & 221 & 215 & 221 & 1 \\
39 & $0.719224$ & $2s^{2}-7s+4$ & 221 & 215 & 221 & 1 \\
\textbf{40} & $0.732051$ & $s^{2}+2s-2$ & 221 & 203 & 225 & 4 \\
41 & $\tfrac{3}{4}$ & --- & 225 & 211 & 225 & 3 \\
42 & $0.753734$ & $s^{3}-3s^{2}+7s-4$ & 225 & 219 & 225 & 1 \\
43 & $0.763932$ & $s^{2}-6s+4$ & 225 & 219 & 225 & 1 \\
\textbf{44} & $0.767592$ & $3s^{2}-s-1$ & 225 & 217 & 229 & 2 \\
45 & $0.780776$ & $2s^{2}+s-2$ & 229 & 213 & 229 & 3 \\
46 & $\tfrac{4}{5}$ & --- & 229 & 217 & 229 & 2 \\
47 & $0.809017$ & $4s^{2}-2s-1$ & 229 & 223 & 229 & 1 \\
48 & $0.822876$ & $2s^{2}+2s-3$ & 229 & 223 & 229 & 1 \\
\bottomrule
\end{longtable}
\addtocounter{table}{-1}
}

\section{The enumeration for four voters}
\label{app_four}

This appendix describes the enumeration of the faces of the arrangement in $W_4$ that gives Table~\ref{tab_n4}. As for
$n=3$ we count all relatively open faces including those in the boundary of $W_4$, so that the alternating sum of the
numbers of faces of the dimensions $0,1,2,3$ equals $1$.

At each of the seven parameters the $648$ score-difference vectors, taken up to sign, define $632$ distinct hyperplanes, since
the $24$ vectors whose entries all have the same absolute value $1$, $s$, or $1-s$ span just $8$ hyperplanes. Together with
the four boundary hyperplanes of $W_4$ these are $636$ hyperplanes. Of these, $324$ meet the closed simplex, the four
boundary hyperplanes included, and $251$ meet its interior. For $s=\tfrac12$ the score-difference vectors, taken up to sign, are
$128$ and span $120$ hyperplanes. Together with the four boundary hyperplanes these are $124$ hyperplanes, of which $69$ meet
$W_4$ and $43$ its interior. Table~\ref{tab_n4faces} gives the numbers of faces. For $s=\tfrac12$ we get
$N_4(\tfrac12)=5255$. An enumeration at one of the seven parameters
takes about two minutes on a single processor core.

\begin{table}[htp]
  \centering
  \begin{tabular}{lccccc}
    \toprule
    $s$ & vertices & edges & two-dimensional & three-dimensional & faces \\
    \midrule
    the seven parameters & $152555$ & $483931$ & $505295$ & $173918$ & $1315699$ \\
    $\tfrac12$ & $520$ & $1945$ & $2275$ & $849$ & $5589$ \\
    \bottomrule
  \end{tabular}
  \caption{Numbers of faces of the arrangement in $W_4$.}
  \label{tab_n4faces}
\end{table}

For $s=p/q$ we multiply all rows by $q$. The cofactor vector of a triple $r_1,r_2,r_3$ is the vector $\kappa$ with
$r\cdot\kappa=\det(r_1,r_2,r_3,r)$ for all $r$. For a linearly independent triple of the $324$ rows that meet $W_4$,
the primitive integer multiple of $\kappa$ or $-\kappa$ is a vertex if it lies in the cone of ordered weights. Let
$r$ and $r'$ be linearly independent normals of two hyperplanes through a vertex $v$. Since $v_0>0$, the vectors $r$, $r'$, and $e_0$ are linearly independent, and the plane $r^\perp\cap r'^\perp$
is spanned by $v$ and the cofactor vector $d$ of the triple $r,r',e_0$, which has $d_0=0$. The directions $\pm d$ are the
directions of edges at $v$. For a hyperplane with normal $r$ all these directions lie in the two-dimensional space
$\{x:r\cdot x=0,\,x_0=0\}$, and we order them by angle after dropping a coordinate $x_j$ with $r_j\neq0$ and projecting to the other two of $x_1,x_2,x_3$. This needs only integer cross products. Two consecutive directions
$d_1,d_2$ give a two-dimensional face at $v$, and with $d_3=\pm r$ they give the two adjacent three-dimensional faces. A
row $r''$ has on such a face the sign of the first non-zero number among $r''\cdot v$, $r''\cdot d_1$, $r''\cdot d_2$, and
$r''\cdot d_3$, where faces of lower dimension use only the first entries. Faces with a negative sign at an ordering vector
are discarded. The game of a face is read off the signs of the rows $r_{\pi,h,k}$ for all $6^4$ profiles $\pi$ and the
pairs $h<k$ as in step~6 of Section~\ref{sec_proof}.

A face is found at each of its vertices. For Table~\ref{tab_n4faces} each face is counted only at its lexicographically
smallest vertex, after scaling the vertices to coordinate sum $1$. An edge direction $d$ at $v$ leads to a larger point
if the first non-zero entry of $(v_0+\dots+v_3)\,d-(d_0+\dots+d_3)\,v$ is positive, and the face is counted at $v$ if all
its edges at $v$ do so, where its edges at $v$ are the directions $\pm d$ whose sign vector has in each coordinate the
entry $0$ or the entry of the face. Alternatively one stores the sign vectors of all faces and removes duplicates, which gives the same numbers at $s=\tfrac12$.

\section*{Acknowledgments}

The author thanks Stefan Napel and Alexander Mayer for introducing the problem and for helpful comments.

%% Bibliography inlined from BibTeX (abbrv style, source: work_fme_merged.bib)

\end{document}